\documentclass[11pt,letterpaper,leqno]{amsart}
\usepackage{amsmath,amssymb,mathtools}
\usepackage{microtype}
\usepackage[letterpaper,textwidth=6.06in,textheight=8.65in,centering,headsep=15pt]{geometry}
\usepackage{xcolor}
\definecolor{refblue}{RGB}{26,53,148}
\usepackage[colorlinks=true,linkcolor=refblue,citecolor=refblue,urlcolor=refblue,
  pdfauthor={Yangyang Li, Xiao Ma, Minhui Zhu},pdftitle={The Polynomial Bernstein Problem and Lewis's Conjecture},
  bookmarksnumbered=true]{hyperref}

\newtheorem{theorem}{Theorem}[section]
\newtheorem{proposition}[theorem]{Proposition}
\newtheorem{lemma}[theorem]{Lemma}
\newtheorem{corollary}[theorem]{Corollary}

\newcommand{\R}{\mathbb R}
\newcommand{\C}{\mathbb C}
\newcommand{\HH}{\mathcal H}
\newcommand{\Levi}{\mathcal L}
\newcommand{\E}{\mathcal E}
\newcommand{\eps}{\varepsilon}
\newcommand{\dd}{\,\mathrm{d}}
\newcommand{\norm}[1]{\lVert#1\rVert}
\DeclareMathOperator{\Div}{div}
\DeclareMathOperator{\ord}{ord}
\DeclareMathOperator{\graph}{graph}
\DeclareMathOperator{\Frac}{Frac}

\newcommand{\doi}[2]{\href{https://doi.org/#1}{#2}}
\newcommand{\secref}[1]{\S\ref{#1}}
\newcommand{\step}[1]{\par\smallskip\noindent\textit{#1.}\enspace}
\allowdisplaybreaks[1]
\title[The polynomial Bernstein problem and Lewis's conjecture]
{The Polynomial Bernstein Problem and Lewis's Conjecture}
\author{Yangyang Li}
\address{Department of Mathematics, University of Notre Dame, Notre Dame, IN 46556, USA}
\email{\href{mailto:yangyangli@nd.edu}{yangyangli@nd.edu}}
\author{Xiao Ma}
\address{Artificial General Intelligence Institute, University of Science and Technology of China, \mbox{Shanghai, China}}
\email{\href{mailto:mx4609@ustc.edu.cn}{mx4609@ustc.edu.cn}}
\author{Minhui Zhu}
\address{Data Science and Learning Division, Argonne National Laboratory, Lemont, IL 60439, USA}
\address{University of Chicago, Chicago, IL 60439, USA}
\email{\href{mailto:minhui.zhu@anl.gov}{minhui.zhu@anl.gov}}
\dedicatory{Dedicated to Leon Simon for his profound contributions to geometric measure theory}

\begin{document}

\begin{abstract}
We show that any polynomial solution to the minimal surface equation on $\R^n$ is affine. We also confirm a conjecture of J.~L.~Lewis that a nonconstant real analytic $p$-harmonic function has no critical point if $1<p<\infty$ and $p\ne 2$. Both results follow from a classification of real homogeneous polynomials $P$ for which $|\nabla P|^2$ divides $\langle\nabla P,\nabla|\nabla P|^2\rangle$.
\end{abstract}

\maketitle

\section{Introduction}\label{sec:intro}

Suppose that $f: \mathbb{R}^n \to \mathbb{R}$ is a smooth function. The graph of $f$ in $\mathbb{R}^{n+1}$ is a \emph{minimal hypersurface} if and only if $f$ solves the minimal surface equation:
\begin{equation*}
  \Div\left(\frac{\nabla f}{\sqrt{1+|\nabla f|^2}}\right)=0.
\end{equation*}
A classical theorem of S.~Bernstein \cite{Ber27} asserts that every entire minimal graph over $\R^2$ is a plane. The Bernstein problem asks whether this rigidity result holds in higher dimensions.

In the 1960s, the problem was answered affirmatively to dimensions up to $7$ through the works of W.~H.~Fleming \cite{Fle62}, E.~De Giorgi \cite{DG65}, F.~J.~Almgren, Jr.~\cite{Alm66} and J.~Simons \cite{Sim68}. In 1969, building on the Simons cone~\cite{Sim68}, E.~Bombieri, E.~De Giorgi and E.~Giusti \cite{BDGG69} constructed non-affine entire solutions to the minimal surface equation on $\R^n$ for $n\geq 8$.

A natural question raised by L.~Simon \cite{Sim97} is whether one
can find such a solution among \emph{polynomials} (see also
\cite[\S7.1]{Moo24}). In this paper, we give a negative answer to
this question in all dimensions.

\begin{theorem}[Polynomial Bernstein theorem]\label{thm:bernstein}
Let $f$ be a real polynomial on $\R^n$ satisfying
\begin{equation}\label{eq:mse}
  \Div\left(\frac{\nabla f}{\sqrt{1+|\nabla f|^2}}\right)=0.
\end{equation}
Then $f$ is affine.
\end{theorem}

Recently, Y.~Guo \cite{Guo26} studied the tangent cone at infinity
of a polynomial minimal graph and showed that the highest degree
homogeneous part of any non-affine polynomial solution to
\eqref{eq:mse} has a sign-changing irreducible factor of degree
at least $3$. He also ruled out quadratic and cubic solutions.

The problem was recently settled for polynomials of degree at most four and in dimension eight \cite{Con26a,Con26b}, respectively. Independently, the first two authors settled the case of dimension eight and subsequently extended the result to dimension nine. More recently, the first author and the third author further extended it to dimensions ten and eleven. These results will be made publicly available.

It turns out that the proof provides an affirmative answer to a question of J.~L.~Lewis \cite{Lew80}: Given $1<p<\infty$ and a domain $\Omega\subset\R^n$, recall that $u\in W^{1,p}_{\mathrm{loc}}(\Omega)$ is \emph{$p$-harmonic} if it satisfies:
\begin{equation}\label{eq:plap}
  \Div\big(|\nabla u|^{p-2}\nabla u\big)=0
\end{equation}
in the weak sense. A $p$-harmonic function is real analytic near any point where its gradient does not vanish (see e.g.~\cite{LV16}). In 1980, Lewis asked whether the converse holds for nonconstant functions when $p\ne 2$. He settled the planar case. We prove the following.

\begin{theorem}[Lewis's conjecture]\label{thm:lewis}
Let $1<p<\infty$, $p\ne 2$, and let $u$ be a real analytic $p$-harmonic function on a connected open subset $\Omega$ of $\R^n$. If $\nabla u(x_0)=0$ for some $x_0\in\Omega$, then $u$ is constant.
\end{theorem}

As observed by Lewis \cite[Remark~4]{Lew80}, it suffices to rule out nonzero homogeneous $p$-harmonic polynomials of degree $d\geq 2$ (see also \cite[Conjecture~1.1]{Tka16} and \cite{LV16}). Indeed, if $x_0$ is a critical point, one can consider the first nonzero term in the Taylor expansion of $u-u(x_0)$ at $x_0$. For a polynomial solution, one can also consider its highest degree term. In particular, we obtain the following rigidity result.

\begin{corollary}\label{cor:poly}
For $1<p<\infty$, $p\ne 2$, every $p$-harmonic polynomial on $\R^n$ is affine.
\end{corollary}

In addition to the two-dimensional case, Lewis \cite{Lew80} settled the case $d=2$ in all dimensions. The cases $d=3$ and $d=4$ were proved by V.~G.~Tkachev \cite{Tka16} and J.~L.~Lewis and A.~Vogel \cite{LV16}, respectively. The latter also treated the case $d=5$ and $n=3$. More recently, J.~J.~Manfredi and A.~Sobral \cite{MS26} proved Corollary~\ref{cor:poly} for $n\geq 3$ and
$p\geq n-1/13$. W. Dai and Y. Li \cite{DL26} proved it for $n\leq 4$, and for $n\leq 8$ when $p>2$.

The same proof strategy works for both problems due to the following common feature.

\subsection{A common feature of the two equations}
For a smooth function $v$ and $q\in\R$, let
\begin{equation}\label{eq:Eq}
  \E_q(v)=|\nabla v|^2\Delta v
       +\frac{q-2}{2}\langle\nabla v,\nabla|\nabla v|^2\rangle.
\end{equation}
We are interested in the equation $\E_q(P)=0$ for a real homogeneous polynomial $P$ of degree $d\geq 2$.

First, we can write \eqref{eq:mse} as $\Delta f+\E_1(f)=0$. If $f$ has degree $d\geq 2$, its highest degree part $P$ satisfies
$\E_1(P)=0$, as one sees by collecting the terms of degree $3d-4$. This amounts to saying that each level set of $P$ is minimal at its regular points. Note that any power of a linear function has this property.

Second, a real analytic solution $u$ to \eqref{eq:plap} satisfies $\E_p(u)=0$. Indeed, we have
\[
    \Div(|\nabla u|^{p-2} \nabla u) = |\nabla u|^{p-4} \E_p(u),
\]
and if $|\nabla u| = 0$, $\E_p(u) = 0$ automatically. If $u$ is nonconstant and $x_0$ is a critical point, we let $P$ be the first nonconstant term of its Taylor expansion at
$x_0$. This time, $\E_p(P)=0$ follows by considering the terms of
\emph{lowest} degree $3d-4$.

In both cases $q\ne 2$. Thus, letting $G=|\nabla P|^2$, we have
\begin{equation}\label{eq:division}
       G\ \big|\ \langle\nabla P,\nabla G\rangle
       \qquad\text{in }\R[x_1,\ldots,x_n].
\end{equation}
In other words, $G$ is a \emph{Darboux polynomial} of the vector field $\nabla P$. We show that \eqref{eq:division} alone suffices to classify $P$.

\begin{theorem}\label{thm:classification}
Let $P$ be a nonzero real homogeneous polynomial of degree $d\geq 1$
on $\R^n$. Then \eqref{eq:division} holds if and only if, up to an
orthogonal change of coordinates and multiplication by a nonzero
constant, $P$ is of one of the following forms.
\begin{enumerate}
\item $P=x_1^d$.
\item $P=(x_1^2+\cdots+x_k^2)^{d/2}$, where $2\leq k\leq n$
and $d$ is even.
\end{enumerate}
\end{theorem}

\subsection{Outline of the proof}
To prove Theorem~\ref{thm:classification}, we may assume $n,d\geq 2$. We first complexify $P$ and $G$ and show that
\begin{equation}\label{eq:inclusion}
  \{z\in\C^n:G(z)=0\}\subset\{z\in\C^n:P(z)=0\}.
\end{equation}
Over $\R$ this follows immediately from Euler's identity. Over $\C$, $\sum_j P_{z_j}^2$ may vanish even when $\nabla P$ does not vanish. In fact, by \eqref{eq:division}, at a regular point of $\{G=0\}$ the vector $\nabla P$ is tangent to $\{G=0\}$ and is null with respect to the complex bilinear form.

The key observation is that, away from complex multiples of real vectors, the \emph{Lie norm} $L$ on $\C^n$ has the property that $\partial\log L$ is also null. Consequently the \emph{Levi form} of $\log L$ vanishes in this direction. If \eqref{eq:inclusion} fails, the maximum of $|P|/L^d$ on $\{G=0\}\setminus\{0\}$ is positive. We perturb $\log(|P|/L^d)$ to test the second derivative in this null direction. One difficulty is that $\partial\log L$ need not be tangent to $\{G=0\}$ after the perturbation. Moreover, $\nabla G$ may vanish on a whole component of $\{G=0\}$. In \secref{sec:complex}, we overcome both difficulties by working with an unconstrained maximum and estimating the error in the choice of the direction.

By \eqref{eq:inclusion}, every irreducible factor of $G$ divides $P$. In \secref{sec:factors}, we show that if $F$ is a real irreducible factor of $P$ of multiplicity $a$, then its multiplicity in $G$ is at most $2a-1$. Thus $P^2/G$ is a quadratic polynomial divisible by \emph{every} irreducible factor of $P$. Theorem~\ref{thm:classification} then follows readily. Finally, in \secref{sec:applications}, we apply the classification to prove Theorems~\ref{thm:bernstein} and~\ref{thm:lewis}.

\section*{Acknowledgments}

Y. Li gratefully acknowledges support from the Simons Foundation through its Travel Support for Mathematicians program (2026--2031). This research was supported in part by the Notre Dame Center for Research Computing through its high-performance computing resources, and by the Argonne Leadership Computing Facility, a U.S.\ Department of Energy Office of Science User Facility operated under Contract No.\ DE-AC02-06CH11357.

\section*{Disclosure of AI use}

About seven months before writing this paper, we began experimenting with frontier large language models on the polynomial Bernstein problem. In October 2026, Li and Ma proved the theorem in dimension eight. In November, they learned of the results reported on Conjectures.io~\cite{Con26a,Con26b} and extended the theorem to dimension nine. More recently, Li, Ma, and Zhu used high-performance computing to settle the problem in dimensions
ten and eleven.

We then asked whether the polynomial Bernstein problem might exhibit a phase transition in higher dimensions, with non-affine polynomial solutions appearing for the first time. While we were searching for such counterexamples, a large language model, GPT-6.3 Astra (within Codex and with local project files and data), discovered the proof presented in this paper.

\section{The complex zero set of the squared gradient}\label{sec:complex}

Throughout this section, we use the same notation for a real polynomial and its complexification. For $z,w\in\C^n$, we write
\[
   z\cdot w=\sum_{j=1}^n z_jw_j,\qquad \norm{z}^2=z\cdot\bar z.
\]
For a polynomial $P$, we write $\nabla P(z)=(P_{z_1}(z),\ldots,P_{z_n}(z))$. In particular, the complexification of $|\nabla P|^2$ for a real polynomial $P$ is $G=\nabla P\cdot\nabla P$.

\begin{proposition}\label{prop:complex}
Let $P$ be a nonzero real homogeneous polynomial of degree $d\geq 2$. Suppose there is a polynomial $Q$ such that
\begin{equation}\label{eq:darboux}
     \nabla P\cdot\nabla G=QG.
\end{equation}
Then every complex zero of $G$ is a zero of $P$.
\end{proposition}

\subsection{Motivation and the choice of norm}\label{subsec:lie}

Suppose, to the contrary, that $G(z_*)=0$ and $P(z_*)\ne 0$.
A first attempt is to maximize $|P|$ on the compact set
\[
   Z=\{z\in\C^n:\norm z=1,\ G(z)=0\}.
\]
By homogeneity this is equivalent to maximizing $|P(z)|/\norm z^d$
on $\{G=0\}\setminus\{0\}$. The maximum is positive, so we can
take the logarithm near a maximum point.

To see what the second derivative test gives, consider pairs of
directions $v$ and $iv$. For a real-valued $C^2$ function $F$, write
\[
  \partial F(z)=(F_{z_1}(z),\ldots,F_{z_n}(z)),\qquad
  \partial_{z_j}=\tfrac12(\partial_{x_j}-i\partial_{y_j}),\quad z_j=x_j+iy_j.
\]
The \emph{Levi form} of $F$ is
\[
   \Levi_F(z;v)=\sum_{j,k=1}^n F_{z_j\bar z_k}(z)v_j\bar v_k
       =\left.\frac{\partial^2}{\partial t\partial\bar t}
                F(z+tv)\right|_{t=0},\qquad t\in\C.
\]
Thus $4\Levi_F(z;v)$ is the sum of the second derivatives along
$z+tv$ and $z+itv$ at $t=0$ for real $t$. At a local maximum on
$\{G=0\}$ with $\nabla G(z)\ne 0$, we have $\Levi_F(z;v)\leq 0$
for every tangent vector $v$. Indeed, we can replace $z+tv$ in
the formula by any holomorphic curve through $z$ with derivative
$v$ at zero, and at a regular point we can choose such a curve in
$\{G=0\}$.

Where $P(z)\ne 0$, the two second derivatives of $\log|P|$ cancel
since $P$ is holomorphic. Hence for $F(z)=\log|P(z)|-d\log\norm z$,
\[
  \Levi_F(z;v)=-\frac{d}{2\norm z^4}
   \big(\norm z^2\norm v^2-|\bar z\cdot v|^2\big).
\]
This is strictly negative in every direction except complex multiples
of $z$, along which the ratio is constant. The test therefore gives
no information.

Let us look for a norm $N$ for which the second derivative test
gives equality in another tangent direction. To see how
\eqref{eq:darboux} can help us find one, suppose $\log|P|-d\log N$
has a maximum on $\{G=0\}\setminus\{0\}$ at $z$, where
$\nabla G(z)\ne0$ and $N$ is smooth. Set
\[
   \xi=\frac{\nabla P(z)}{2P(z)},\qquad
   u=\frac{\nabla G(z)}{\norm{\nabla G(z)}},\qquad
   \eta_N(z)=\partial(\log N)(z).
\]
A vector $v$ is tangent precisely when $v\cdot u=0$.
Thus \eqref{eq:darboux} says that $\xi$ is tangent, and $G(z)=0$
says that $\xi\cdot\xi=0$. Since $\xi-d\eta_N(z)$ vanishes on tangent
vectors, we obtain
\[
   d\eta_N(z)=\xi+cu,\qquad d^2\eta_N(z)\cdot \eta_N(z)=c^2(u\cdot u)
\]
for some $c\in\C$. In particular, if $\eta_N(z)\cdot \eta_N(z)=0$, then
$d\eta_N(z)\cdot u=c(u\cdot u)=0$, without dividing by $u\cdot u$.
This suggests looking for a norm satisfying
\[
   \partial(\log N)(z)\cdot\partial(\log N)(z)=0.
\]
Such an identity would also give $\Levi_{\log N}(z;\eta_N(z))=0$ by
differentiation with respect to $\bar z$, as we verify below.

We may exclude complex multiples of real vectors from this search.
Indeed, if $z=\lambda x$ with $x\in\R^n$ and $\lambda\ne 0$, then
$G(z)=0$ implies $\nabla P(x)=0$ since $P$ is real. Euler's identity
gives $dP(x)=x\cdot\nabla P(x)=0$, so $P(z)=0$.

To find $N$, impose invariance under real orthogonal transformations
and multiplication by complex numbers of modulus one. Up to these
transformations we can write
\[
   z=ae_1+ibe_2,\qquad a\geq b>0,
\]
where $a,b$ are the singular values of the real matrix
$[\Re z,\Im z]$. Write $N(z)=g(a,b)$. When $a>b$, the first
variations of $a,b$ at this point are $\mathrm{d}x_1,\mathrm{d}y_2$,
respectively, as is seen by differentiating the two distinct
eigenvalues of the Gram matrix of the columns. Hence
\[
   \partial N(z)=\tfrac12\big(g_a(a,b)e_1-ig_b(a,b)e_2\big).
\]
Our condition becomes $g_a^2=g_b^2$. Taking $g_a=g_b$ makes
$g$ a function of $a+b$ alone. Homogeneity and the normalization
$N(e_1)=1$ then give $g(a,b)=a+b$, also at $a=b$ by continuity.
Since $\norm z^2=a^2+b^2$ and $|z\cdot z|=a^2-b^2$, this is
the \emph{Lie norm} \cite{Mor99}
\[
   L(z)=\sqrt{\norm z^2+\sqrt{\norm z^4-|z\cdot z|^2}}.
\]
It satisfies $\norm z\leq L(z)\leq\sqrt{2}\norm z$ and is smooth
away from complex multiples of real vectors, including at points
where $a=b>0$. This norm also gives the classical bound
\[
   |P(z)|\leq L(z)^d\max_{\substack{x\in\R^n\\ \norm x\leq 1}}|P(x)|
\]
for homogeneous polynomials \cite[pp.~141--142]{Bar99}.

\subsection{The perturbation argument}\label{subsec:perturb}

We now maximize
\[
  \Psi(z)=\log|P(z)|-d\log L(z)
\]
on $Z$, setting $\Psi(z)=-\infty$ when $P(z)=0$. The set $S$ of
maximizers is nonempty and compact, and $P$ does not vanish on $S$.
By the preceding argument, $L$ is smooth near $S$.

The direction $\eta(z)=\partial(\log L)(z)$ was chosen to give
$\Levi_\Psi(z;\eta(z))=0$. Equality is consistent with a maximum.
To make the sum of the two second derivatives positive, we want to
add $\eps\phi$ to $\Psi$, where $\eps>0$ and
$\Levi_\phi(z;\eta(z))>0$. How can we do this while preserving
invariance under scaling?

The identity $z\cdot\eta(z)=1/2$ follows by differentiating
$\log L(\lambda z)=\log|\lambda|+\log L(z)$ with respect to
$\lambda$ at $1$. Together with $\eta(z)\cdot\eta(z)=0$, this
shows that $\eta(z)$ cannot be a multiple of $z$ and that the
polynomial $z\cdot z$ changes by exactly $t$ along $z+t\eta(z)$. This suggests
taking its squared modulus and dividing by $L(z)^4$. We record
the calculation for an arbitrary function of this ratio, since
we will need to adjust the size of its second derivative.

\begin{lemma}\label{lem:lie}
For $z\in\C^n$ that is not a complex multiple of a real vector, set
\[
    \eta(z)=\partial(\log L)(z),\qquad s(z)=\frac{|z\cdot z|^2}{L(z)^4}.
\]
Then for all $v\in\C^n$,
\begin{equation}\label{eq:null}
  \begin{gathered}
    \eta(z)\cdot\eta(z)=0,\qquad z\cdot\eta(z)=\frac12,\\
    \Levi_{\log L}(z;v)=\Levi_{\log L}(z;v-\eta(z)).
  \end{gathered}
\end{equation}
If $\phi=f\circ s$ for a real-valued $C^2$ function $f$ on a
neighborhood of $[0,1]$, then
\begin{equation}\label{eq:test}
  \begin{aligned}
   |\partial\phi(z)\cdot\eta(z)|&=\frac{|f'(s(z))|\sqrt{s(z)}}{L(z)^2},\\
   \Levi_\phi(z;\eta(z))&=\frac{f'(s(z))+s(z)f''(s(z))}{L(z)^4}.
  \end{aligned}
\end{equation}
\end{lemma}

\begin{proof}
For $z=ae_1+ibe_2$ with $a>b>0$, the calculation in
\secref{subsec:lie} gives
\[
   \eta(z)=\frac{e_1-ie_2}{2(a+b)}.
\]
This also holds when $a=b>0$ by smoothness of $L$. The first two
identities in \eqref{eq:null} follow in these coordinates, hence
in general since $\eta(e^{i\theta}Rz)=e^{-i\theta}R\eta(z)$ for
every real orthogonal matrix $R$ and $\theta\in\R$.
Differentiating $\eta(z)\cdot\eta(z)=0$ with respect to $\bar z_k$, we have
\[
    \sum_j(\log L)_{z_j\bar z_k}(z)\eta_j(z)=0
           \qquad\text{for each }k.
\]
This gives the last identity in \eqref{eq:null} by Hermitian symmetry.

To see \eqref{eq:test}, fix $z$ and set $v=\eta(z)$. By \eqref{eq:null},
\[
  (z+tv)\cdot(z+tv)=z\cdot z+t,\qquad
  \partial(\log L)(z)\cdot v=0,\qquad \Levi_{\log L}(z;v)=0.
\]
Differentiating
\[
   s(z+tv)=|z\cdot z+t|^2 e^{-4\log L(z+tv)}
\]
at $t=0$ gives
\[
   \partial s(z)\cdot v=\frac{\overline{z\cdot z}}{L(z)^4},\qquad
   \Levi_s(z;v)=\frac{1}{L(z)^4}.
\]
Now \eqref{eq:test} follows from the chain rule.
\end{proof}

At each point covered by the lemma, the directions in which the Levi form of $\log L$
vanishes are exactly the complex linear combinations of $z$ and
$\bar z$ \cite{BLMP17,SS19}. We only need the direction given by \eqref{eq:null}.

Taking $f(t)=t$ already gives a strictly positive Levi form in
the desired direction. The problem is that a maximum of
$\Psi+\eps\phi$ on $\{G=0\}$ may occur where $\eta(z)$ is no
longer tangent. We next estimate the cost of changing direction.

\subsection{A maximum principle on the zero set of \texorpdfstring{$G$}{G}}\label{subsec:max}

Fix a closed neighborhood $W$ of $S$ in the unit sphere disjoint
from complex multiples of real vectors and on which $P\ne 0$.
Let $\Lambda$ be a constant such that
\begin{equation}\label{eq:Lambda}
    |\Levi_{\log L}(z;v)|\leq \Lambda\norm v^2
          \quad\text{for all } z\in W,\ v\in\C^n.
\end{equation}

Suppose first that $\Psi+\eps\phi$ has a local maximum on
$\{G=0\}$ at a point $z\in W$ with $\nabla G(z)\ne 0$. As in
\secref{subsec:lie}, the first derivative test gives
\[
  w\coloneqq d\eta(z)-\eps\partial\phi(z)=\xi+cu,\qquad
  \xi=\frac{\nabla P(z)}{2P(z)},\qquad
  u=\frac{\nabla G(z)}{\norm{\nabla G(z)}}.
\]
The nearest tangent vector to $\eta(z)$ is
$v=\eta(z)-(\eta(z)\cdot u)\bar u$. The second derivative test
along $v$, together with \eqref{eq:null} and \eqref{eq:Lambda}, gives
\[
   \eps\Levi_\phi(z;v)\leq d\Levi_{\log L}(z;v-\eta(z))
      \leq d\Lambda\norm{v-\eta(z)}^2.
\]
Thus we need to control the \emph{square} of the distance to the
tangent space.

The calculation that gave tangency when $\eps=0$ now gives just
such a bound. Since $\xi\cdot\xi=\xi\cdot u=0$ and $\norm u=1$,
\begin{equation}\label{eq:normal}
   |w\cdot u|^2=|c|^2|u\cdot u|^2
   \leq |c|^2|u\cdot u|=|w\cdot w|.
\end{equation}
In particular we never divide by $u\cdot u$, which may vanish.
The constant term in $w\cdot w$ drops out since $\eta(z)\cdot\eta(z)=0$,
leaving
\[
  w\cdot w=-2d\eps\,\partial\phi(z)\cdot\eta(z)
             +\eps^2\partial\phi(z)\cdot\partial\phi(z).
\]
It follows that
\begin{equation}\label{eq:error}
 \begin{aligned}
  d^2\norm{v-\eta(z)}^2
   &=d^2|\eta(z)\cdot u|^2\\
   &\leq 2|w\cdot u|^2+2\eps^2\norm{\partial\phi(z)}^2\\
   &\leq 4d\eps|\partial\phi(z)\cdot\eta(z)|
              +4\eps^2\norm{\partial\phi(z)}^2.
 \end{aligned}
\end{equation}
We will use the algebra in \eqref{eq:normal}--\eqref{eq:error}
even when $\nabla G(z)=0$.
If $\norm u\leq 1$, $\xi\cdot\xi=\xi\cdot u=0$ and
$w=\xi+cu$ as above, the same estimate holds for
$v=\eta(z)-(\eta(z)\cdot u)\bar u$. The equality in the first
line of \eqref{eq:error} then becomes an inequality $\leq$,
and \eqref{eq:normal} is unchanged.

Returning to the regular case, we substitute \eqref{eq:error} into
the second derivative estimate and divide by $\eps$ to obtain
\[
  \Levi_\phi(z;v)\leq 4\Lambda|\partial\phi(z)\cdot\eta(z)|
      +\frac{4\Lambda}{d}\eps\norm{\partial\phi(z)}^2.
\]
As $\eps$ tends to zero, the last term vanishes and
$\norm{v-\eta(z)}\to 0$. Since $\Psi$ is constant on $S$, the
perturbation favors the points of $S$ where $\phi$ is largest.
This suggests the following maximum principle, which holds even
if $\nabla G$ vanishes at every maximum point.

\begin{lemma}\label{lem:test}
Let $\phi$ be a real-valued $C^2$ function in a conical neighborhood
of $W$ such that $\phi(rz)=\phi(z)$ for all $r>0$.
Then at some maximum point $z$ of $\phi$ on $S$, we have
\begin{equation}\label{eq:necessary}
   \Levi_\phi(z;\eta(z))\leq 4\Lambda\,
                  |\partial\phi(z)\cdot\eta(z)|.
\end{equation}
\end{lemma}

We can now see how to choose $f$. The constant $\Lambda$ is fixed
before we choose $\phi$. By \eqref{eq:test}, to contradict
\eqref{eq:necessary} with $\phi=f\circ s$ and $f'>0$, it suffices
to have
\[
   1+t\,\frac{f''(t)}{f'(t)}>8\Lambda\sqrt t
       \qquad (0\leq t\leq 1),
\]
since $0\leq s(z)<1$ and $L(z)^2\leq 2$ on $S$.
This suggests making $f''/f'$ a large constant.

\begin{proof}[Proof of Proposition~\ref{prop:complex} assuming Lemma~\ref{lem:test}]
Take $f(t)=e^{Kt}$ with $K>16\Lambda^2$. Then $\phi=f\circ s$
is invariant under scaling and smooth near $W$. For $t>0$,
\[
   1+Kt\geq 2\sqrt{Kt}>8\Lambda\sqrt t,
\]
and the required strict inequality holds also at $t=0$.
Thus \eqref{eq:necessary} fails at every point of $S$, a contradiction.
\end{proof}

\subsection{Proof of the maximum principle}\label{subsec:penalty}

To prove Lemma~\ref{lem:test} without assuming $\nabla G(z)\ne 0$,
we allow the maximum to move off $\{G=0\}$ and subtract a large multiple of
$|G|^2$, normalized to preserve homogeneity. We will recover the
relations used in \eqref{eq:normal} in the limit.

\step{Step 1. An unconstrained maximum}
Let $h=2d-2$ be the degree of $G$. Given $\eps>0$ and $M>0$,
let $z_M$ be a maximum point on $W$ of
\begin{equation}\label{eq:penalty}
    F_M(z)=\Psi(z)+\eps\phi(z)-MU(z),\qquad U(z)=\frac{|G(z)|^2}{L(z)^{2h}}.
\end{equation}
For the moment we fix $\eps$. By comparison with a point of $S$,
$MU(z_M)$ is bounded. Passing to a subsequence as $M\to\infty$,
we may assume $z_M\to z_\eps\in Z\cap W$. By comparison with any
point of $Z\cap W$, $z_\eps$ maximizes $\Psi+\eps\phi$ on $Z\cap W$.
In particular, comparing with $z_\eps$ itself, we have
\begin{equation}\label{eq:penaltyzero}
  0\leq MU(z_M)\leq(\Psi+\eps\phi)(z_M)
                   -(\Psi+\eps\phi)(z_\eps)\longrightarrow 0.
\end{equation}

As $\eps\to 0$, any limit point of such $z_\eps$ belongs to $S$.
Moreover, since $\Psi(z_\eps)\leq\max_Z\Psi$, we have
$\phi(z_\eps)\geq\max_S\phi$. Thus any such limit point maximizes
$\phi$ on $S$. It follows also that, for $\eps$ sufficiently small
and then $M$ sufficiently large along the subsequence, $z_M$ is
in the relative interior of $W$. Since all the terms in
\eqref{eq:penalty} are invariant under positive dilations, $z_M$
is a local maximum in $\C^n$. Until the last step we let
$M\to\infty$ with $\eps$ fixed.

\step{Step 2. The cost of the penalty}
At $z_M$ define
\[
   \xi=\frac{\nabla P(z_M)}{2P(z_M)},\qquad
   \gamma=\frac{\sqrt M\,G(z_M)}{L(z_M)^h},\qquad
   b=\frac{\sqrt M\,\nabla G(z_M)}{L(z_M)^h}.
\]
Then $|\gamma|^2=MU(z_M)\to 0$ by \eqref{eq:penaltyzero}. The first
derivative test $\partial F_M(z_M)=0$ gives
\begin{equation}\label{eq:first}
   w\coloneqq(d-2h|\gamma|^2)\eta(z_M)-\eps\partial\phi(z_M)
        =\xi-\bar\gamma b.
\end{equation}
Since $G$ is holomorphic, for each fixed vector $v$ we have
\begin{equation}\label{eq:leviU}
   M\Levi_U(z_M;v)=\big|b\cdot v-2h\gamma\,\eta(z_M)\cdot v\big|^2
        -2h|\gamma|^2\Levi_{\log L}(z_M;v).
\end{equation}
Indeed, differentiate $MU(z_M+tv)=M|G(z_M+tv)|^2e^{-2h\log L(z_M+tv)}$
once in each of $t$ and $\bar t$ at $t=0$.

Since $\gamma\to 0$, it suffices to choose bounded vectors $v_M$
with $b\cdot v_M\to 0$ to ensure that
\begin{equation}\label{eq:leviUzero}
   M\Levi_U(z_M;v_M)\longrightarrow 0.
\end{equation}
As before, we want $v_M$ close to $\eta(z_M)$. We hold $v_M$
fixed when differentiating at $z_M$.

\step{Step 3. Choosing the direction}
If $b\ne 0$, projecting onto $\{v:b\cdot v=0\}$ would give
$b\cdot v_M=0$. To use \eqref{eq:normal}, however, we also need
$\xi\cdot u_M\to 0$ for the vector $u_M$ used in the projection.
By \eqref{eq:darboux},
\[
   \xi\cdot b=\frac{Q(z_M)\gamma}{2P(z_M)}.
\]
Dividing by $\norm b$ may lose this small factor when $b$ is small.
In that case there is little to gain by projecting, since
$b\cdot\eta(z_M)$ is already small. This suggests replacing $\norm b$
by a slightly larger denominator, at least $\sqrt{|\gamma|}$.
Set
\[
   r=(\norm b^2+|\gamma|)^{1/2},\qquad
   u_M=\frac b r,\qquad
   v_M=\eta(z_M)-(\eta(z_M)\cdot u_M)\bar u_M,
\]
where $u_M=0$ if $r=0$. Then $\norm{u_M}\leq 1$ and
\[
   |\xi\cdot u_M|\leq\frac{|Q(z_M)|}{2|P(z_M)|}\sqrt{|\gamma|}
       \longrightarrow 0.
\]
For $r>0$, the cost of this change is controlled by
\[
   |b\cdot v_M|=|b\cdot\eta(z_M)|\,\frac{|\gamma|}{\norm b^2+|\gamma|}
      \leq \tfrac12\norm{\eta(z_M)}\sqrt{|\gamma|}.
\]
The bound also holds when $r=0$, proving \eqref{eq:leviUzero}.

To recover the remaining relations from \secref{subsec:max}, write
\eqref{eq:first} as $w=\xi+c_Mu_M$ with $c_M=-\bar\gamma r$.
Although $\norm b$ may grow without bound, $c_M$ stays bounded since
\[
   |c_M|^2=\norm{w-\xi}^2+|\gamma|^3.
\]
Moreover, $\xi\cdot\xi=G(z_M)/(4P(z_M)^2)\to 0$.
Passing to a further subsequence, denote the limits of
$u_M,c_M,v_M,\xi,w$ by $u_\eps,c_\eps,v_\eps,\xi_\eps,w_\eps$,
respectively. We have
\[
 \begin{gathered}
    w_\eps=d\eta(z_\eps)-\eps\partial\phi(z_\eps)
          =\xi_\eps+c_\eps u_\eps,\qquad
    \xi_\eps\cdot\xi_\eps=\xi_\eps\cdot u_\eps=0,\\
    \norm{u_\eps}\leq 1,\qquad
    v_\eps=\eta(z_\eps)-(\eta(z_\eps)\cdot u_\eps)\bar u_\eps .
 \end{gathered}
\]
We can therefore apply \eqref{eq:error} at $z_\eps$, even if
$\nabla G(z_\eps)=0$. This gives
\[
 d^2\norm{v_\eps-\eta(z_\eps)}^2
   \leq 4d\eps|\partial\phi(z_\eps)\cdot\eta(z_\eps)|
          +4\eps^2\norm{\partial\phi(z_\eps)}^2.
\]

\step{Step 4. The second derivative test}
Since $P$ is holomorphic and does not vanish near $z_M$,
$\Levi_{\log|P|}(z_M;v_M)=0$. Thus at $z_M$ we have
\[
   \eps\Levi_\phi(z_M;v_M)\leq d\Levi_{\log L}(z_M;v_M)+M\Levi_U(z_M;v_M).
\]
Letting $M\to\infty$, by \eqref{eq:leviUzero}, \eqref{eq:null},
\eqref{eq:Lambda} and Step~3, we obtain
\begin{align*}
  \eps\Levi_\phi(z_\eps;v_\eps)
  &\leq d\Levi_{\log L}(z_\eps;v_\eps-\eta(z_\eps))
      \leq d\Lambda\norm{v_\eps-\eta(z_\eps)}^2\\
  &\leq 4\Lambda\eps|\partial\phi(z_\eps)\cdot\eta(z_\eps)|
       +\frac{4\Lambda}{d}\eps^2\norm{\partial\phi(z_\eps)}^2.
\end{align*}
Now take a sequence $\eps\downarrow 0$ along which $z_\eps\to z$.
By Step~1, $z$ maximizes $\phi$ on $S$, and by Step~3,
$v_\eps\to\eta(z)$. Dividing the above inequality by $\eps$ and
passing to the limit gives \eqref{eq:necessary}. This finishes the
proof of Lemma~\ref{lem:test}.\hfill$\square$

\section{Proof of Theorem~\ref{thm:classification}}\label{sec:factors}

Let $P$ be as in Theorem~\ref{thm:classification}, with $d\geq 2$,
and assume \eqref{eq:division}. Proposition~\ref{prop:complex}
and Hilbert's Nullstellensatz imply that $G$ divides some power of
$P$ over $\C$, hence also over $\R$ by complex conjugation.
Thus every irreducible factor of $G$ divides $P$. How large a power
of $P$ do we need?

Since $\deg G=2d-2$, the natural candidate is $P^2$. If $G$ divides
$P^2$, then the quotient $A_P=P^2/G$ is a homogeneous quadratic
polynomial. If, in addition, every irreducible factor of $P$ still
divides $A_P$, then the degrees of the distinct irreducible factors
of $P$ sum to at most two.

Both questions reduce to comparing multiplicities. We factor over
$\R$ and write $\ord_F R$ for the multiplicity of an irreducible
factor $F$ in a nonzero polynomial $R$, with $\ord_F R=0$ if
$F\nmid R$. For each irreducible factor $F$ of $P$, we want
$\ord_F G<2\ord_F P$ so that at least one copy of $F$ remains
after division. The following lemma gives this strict inequality
without assuming \eqref{eq:division}.

\begin{lemma}\label{lem:order}
Let $P$ be a nonconstant real homogeneous polynomial and
$G=|\nabla P|^2$. If $F$ is an irreducible factor of $P$, then
\[
             2\ord_F P-2\leq\ord_F G\leq 2\ord_F P-1.
\]
Moreover, if $F$ is linear, then $\ord_F G=2\ord_F P-2$.
\end{lemma}

\begin{proof}
Let $a=\ord_F P$ and write $P=F^aR$, where $F\nmid R$. We have
\begin{equation}\label{eq:factor}
 G=F^{2a-2}\big(a^2R^2|\nabla F|^2
             +2aFR\langle\nabla F,\nabla R\rangle+F^2|\nabla R|^2\big).
\end{equation}
This proves the lower bound. If $F$ is linear, $|\nabla F|^2$ is
a positive constant, which gives the last assertion.

Suppose now that $\ord_F G\geq 2a$. Dividing \eqref{eq:factor}
by $F^{2a-2}$ and reducing modulo $F$, we see that
$|\nabla F|^2=KF$ for some polynomial $K$. Substituting this back
into \eqref{eq:factor} and dividing by one more factor of $F$ gives
\begin{equation}\label{eq:FK}
  |\nabla F|^2=KF,\qquad
  \langle\nabla F,\nabla R\rangle+\frac{a}{2}KR\equiv 0\pmod F .
\end{equation}
Notice that $K\ne 0$ since $F$ is real, and $\deg K=\deg F-2$.

Both identities in \eqref{eq:FK} suggest differentiating in the
direction of $\nabla F$. The first says that this direction is
tangent to $\{F=0\}$, and the second tells us how $R$ changes
in that direction. Since $\{F=0\}$ may have no regular real point,
we work modulo $F$ in the field
\[
       \mathbb K=\Frac\big(\R[x_1,\ldots,x_n]/(F)\big).
\]
We use the same letters for polynomials and their images in $\mathbb K$.
The derivation $D_F=\nabla F\cdot\nabla$ preserves the ideal $(F)$
by \eqref{eq:FK}. Hence it induces a derivation on the quotient ring
and, by the quotient rule, on $\mathbb K$. Writing $b_j=\partial_j F$,
we have in $\mathbb K$
\begin{equation}\label{eq:velocity}
    D_F x_j=b_j,\qquad D_F b_j=\frac K2 b_j,\qquad
    D_F R=-\frac a2 KR.
\end{equation}
Indeed, the middle identity follows by differentiating
$|\nabla F|^2=KF$ with respect to $x_j$ before reducing modulo $F$.

By \eqref{eq:velocity}, the acceleration is proportional to the
velocity, so the direction of motion is constant. This suggests
using one coordinate as a parameter to obtain a straight line.
The same identities give a polynomial that is constant along
this line, since the factors $K/2$ and $-aK/2$ cancel when we
differentiate $b_i^aR$.

Choose $i$ so that $b_i\ne 0$ in $\mathbb K$. This is possible
since a nonzero partial derivative of $F$ has degree less than
$\deg F$. Let $\delta=b_i^{-1}D_F$. By \eqref{eq:velocity},
\[
   \delta x_j=\frac{b_j}{b_i},\qquad
   \delta^2 x_j=0,\qquad \delta(b_i^aR)=0 .
\]
In particular, for $x=(x_1,\ldots,x_n)\in\mathbb K^n$ and any
nonzero polynomial $H\in\R[x_1,\ldots,x_n]$, we have
\begin{equation}\label{eq:line}
    H(x+t\delta x)=\sum_{m=0}^{\deg H}\frac{t^m}{m!}\delta^m\big(H(x)\big)
       \qquad\text{in }\mathbb K[t].
\end{equation}
Indeed, $\delta^2x_j=0$ for each $j$, so the formula holds for
coordinate functions and hence for all polynomials by the Leibniz
rule. Taking $H=F$, we see that the line lies in $\{F=0\}$.

Taking $H=(\partial_iF)^aR$ in \eqref{eq:line}, we obtain
\[
  \big(\partial_i F(x+t\delta x)\big)^aR(x+t\delta x)=b_i^aR(x)\ne 0.
\]
Since this is a nonzero constant in $\mathbb K[t]$,
$\partial_i F(x+t\delta x)$ is constant in $t$. Its coefficient
of $t$ is $\delta b_i=K/2$. Thus $K=0$ in $\mathbb K$, contradicting
the fact that $K\ne 0$ and $\deg K<\deg F$ in $\R[x_1,\ldots,x_n]$.
\end{proof}

\begin{proof}[Proof of Theorem~\ref{thm:classification}]
For $d=1$ the assertion is immediate since $G$ is a positive
constant. Assume $d\geq 2$ and \eqref{eq:division}. As shown at
the beginning of this section, every irreducible factor of $G$
divides $P$. It follows from Lemma~\ref{lem:order} that $A_P=P^2/G$ is a
homogeneous polynomial of degree $2$. Moreover, for each irreducible
factor $F$ of $P$,
\[
         \ord_F A_P=2\ord_F P-\ord_F G\in\{1,2\}.
\]
Every factor of $P$ is homogeneous, as is seen by comparing the
highest and lowest degrees in a product.
If $P$ has a linear factor $\ell$, then $\ell^2$ divides $A_P$.
Hence $P$ has no other irreducible factor and $P=c\ell^d$.

Otherwise, since every irreducible factor of $P$ divides $A_P$,
there is only one such factor $F$ up to a constant multiple,
and $\deg F=2$. In particular, $P=cF^{d/2}$ and $A_P$ is a
constant multiple of $F$. Since $A_P=4F^2/(d^2|\nabla F|^2)$,
$|\nabla F|^2$ is a constant multiple of $F$. Writing
$F(x)=x^{\mathsf T}Bx$ for a
real symmetric matrix $B$, we have $B^2=\lambda B$ for some
$\lambda\ne 0$. All the nonzero eigenvalues of $B$ are therefore
equal. Diagonalizing $B$ gives the second possibility in the
statement, since $F$ is irreducible.

Conversely, the values of $\langle\nabla P,\nabla G\rangle/G$ in
cases (1) and (2) are, respectively,
\[
    2d(d-1)x_1^{d-2}\quad\text{and}\quad
    2d(d-1)(x_1^2+\cdots+x_k^2)^{(d-2)/2}.
\]
This proves the converse since \eqref{eq:division} is preserved by
orthogonal changes of coordinates and nonzero scalar multiples.
\end{proof}

\section{Applications to the two equations}\label{sec:applications}

We first record the following consequence of
Theorem~\ref{thm:classification}.

\begin{corollary}\label{cor:homogeneous}
Let $P$ be a nonzero real homogeneous polynomial of degree $d\geq 2$
on $\R^n$. Suppose that $\E_q(P)=0$ for some $q\geq 1$, $q\ne 2$.
Then $q=1$ and $P$ is a constant multiple of the $d$-th power of a
linear function.
\end{corollary}

\begin{proof}
Since $q\ne 2$, \eqref{eq:Eq} implies \eqref{eq:division}. By
Theorem~\ref{thm:classification}, we may assume $P=x_1^d$ or
$P=(x_1^2+\cdots+x_k^2)^{d/2}$. In the former case, set $k=1$.
Evaluating at the first coordinate vector $e_1$, we have
\[
   \nabla P(e_1)=de_1,\quad P_{11}(e_1)=d(d-1),\quad
   \sum_{j=2}^n P_{jj}(e_1)=d(k-1).
\]
Thus
\begin{equation}\label{eq:axis}
    0=\E_q(P)(e_1)=d^3\big((q-1)(d-1)+k-1\big).
\end{equation}
It follows that $q=1$ and $k=1$.
\end{proof}

\subsection{Polynomial minimal graphs}
By Corollary~\ref{cor:homogeneous}, the leading term of a non-affine
polynomial solution of \eqref{eq:mse} would have to be a power of
a linear function up to a constant multiple. This already contradicts
the structure theorem of Guo \cite[Theorem~1.3(ii)]{Guo26}. For
completeness, we give a direct argument using the monotonicity
formula (see also \cite{Con26a,Con26b}).

\begin{proof}[Proof of Theorem~\ref{thm:bernstein}]
Suppose $f$ has degree $d\geq 2$ and let $P$ be its homogeneous
part of degree $d$. Multiplying \eqref{eq:mse} by
$(1+|\nabla f|^2)^{3/2}$, we obtain
\[
  0=(1+|\nabla f|^2)\Delta f-D^2f[\nabla f,\nabla f]
     =\Delta f+\E_1(f).
\]
Since $3d-4>d-2$, the term of degree $3d-4$ is $\E_1(P)$.
By Corollary~\ref{cor:homogeneous}, after a rotation and possibly
replacing $f$ by $-f$, we may assume that
\[
                    P(x)=c x_1^d,\qquad c>0.
\]
We may also assume that $f(0)=0$ by subtracting a constant.

Let $\Sigma=\graph f\subset\R^{n+1}$, and denote by $B_R$ the
ball in $\R^{n+1}$ of radius $R$ centered at the origin. We claim
that, along the regular radii,
\begin{equation}\label{eq:infty}
    \lim_{R\to\infty}\frac{\HH^n(\Sigma\cap B_R)}{R^n}
       =\begin{cases}
            0 &\text{if }d\text{ is even},\\
            \omega_n &\text{if }d\text{ is odd},
         \end{cases}
\end{equation}
where $\omega_n$ denotes the volume of the unit ball in $\R^n$.

Indeed, extend the upward unit normal of $\Sigma$ by vertical
translations, i.e.,
\[
        \nu(x,t)=\frac{(-\nabla f(x),1)}{\sqrt{1+|\nabla f(x)|^2}}.
\]
By \eqref{eq:mse}, $\Div\nu=0$ in $\R^{n+1}$. Applying the
divergence theorem to $B_R\cap\{(x,t):t>f(x)\}$, whose outward unit
normal along $\Sigma$ is $-\nu$, we have
\begin{equation}\label{eq:flux}
 \frac{\HH^n(\Sigma\cap B_R)}{R^n}
   =\int_{\mathbb S^n}\mathbf{1}_{\{Rt>f(Rx)\}}\,
       \nu(Rx,Rt)\cdot(x,t)\dd\HH^n(x,t).
\end{equation}
Here $R$ is a regular value of the distance function restricted to
$\Sigma$. For $(x,t)\in\mathbb S^n$ with $x_1\ne 0$,
\[
   \frac{f(Rx)}{R^d}\longrightarrow c x_1^d,\qquad
   \frac{\nabla f(Rx)}{R^{d-1}}\longrightarrow cd x_1^{d-1}e_1.
\]
If $d$ is even, the characteristic function in \eqref{eq:flux}
converges to zero almost everywhere. If $d$ is odd, the integrand
converges almost everywhere to $-x_1\mathbf{1}_{\{x_1<0\}}$.
Since the integrand is bounded by $1$ in absolute value and
\[
    \int_{\mathbb S^n\cap\{x_1<0\}}(-x_1)\dd\HH^n=\omega_n
\]
by orthogonal projection onto $\{x_1=0\}$, the claim follows from
the dominated convergence theorem.

On the other hand, for any two positive regular radii $\rho<R$,
the monotonicity formula gives
\begin{equation}\label{eq:monotonicity}
  \frac{\HH^n(\Sigma\cap B_R)}{R^n}
  -\frac{\HH^n(\Sigma\cap B_\rho)}{\rho^n}
  =\int_{\Sigma\cap(B_R\setminus B_\rho)}
        \frac{|X^\perp|^2}{|X|^{n+2}}\dd\HH^n(X).
\end{equation}
To recall the proof, minimality implies
\[
   \Div_\Sigma X^\top=n,\qquad
   \Div_\Sigma\left(\frac{X^\top}{|X|^n}\right)
          =n\frac{|X^\perp|^2}{|X|^{n+2}},
\]
where $X$ is the position vector. Integrate the first identity
over $\Sigma\cap B_s$ for $s=\rho,R$. The outward unit conormal
is $X^\top/|X^\top|$, so the flux of $X^\top/|X|^n$ across
$\Sigma\cap\partial B_s$ is $n s^{-n}\HH^n(\Sigma\cap B_s)$.
Integrating the second identity over the annulus now gives
\eqref{eq:monotonicity}.

Since $0$ is a smooth point of $\Sigma$, the area ratio at the origin
tends to $\omega_n$ as $\rho\downarrow 0$. Taking $\rho\downarrow 0$
and $R\to\infty$ through regular values in \eqref{eq:monotonicity},
we see from \eqref{eq:infty} that $d$ cannot be even. For $d$ odd,
the integral on every annulus vanishes, so $X^\perp=0$ everywhere
by continuity. In particular,
\[
          0=(x,f(x))\cdot\nu(x,f(x))
            =\frac{f(x)-x\cdot\nabla f(x)}{\sqrt{1+|\nabla f(x)|^2}}.
\]
Comparing the terms of degree $d$ gives $P=dP$, a contradiction.
\end{proof}

\subsection{Real analytic \texorpdfstring{$p$}{p}-harmonic functions}

\begin{proof}[Proof of Theorem~\ref{thm:lewis}]
Let $u$ be as in the statement. On $\{\nabla u\ne 0\}$,
\eqref{eq:plap} holds classically. Multiplying it by
$|\nabla u|^{4-p}$ there, we have
\begin{equation}\label{eq:cleared}
  \E_p(u)=|\nabla u|^2\Delta u+(p-2)D^2u[\nabla u,\nabla u]=0.
\end{equation}
At a critical point, both terms on the right hand side vanish.
Thus \eqref{eq:cleared} holds everywhere, also when $1<p<2$.

Suppose $u$ is nonconstant. By translating the critical point to
the origin and subtracting a constant, we may assume
$u(0)=0$ and $\nabla u(0)=0$. By real analyticity and connectedness,
there is a first nonzero homogeneous term $P$ in the Taylor expansion
of $u$ at $0$. Its degree $d$ is at least $2$. Since each term in
\eqref{eq:cleared} is a product of two first derivatives and one
second derivative, its homogeneous part of degree $3d-4$ is
$\E_p(P)$. Hence $\E_p(P)=0$, contradicting
Corollary~\ref{cor:homogeneous}.
\end{proof}

\begin{proof}[Proof of Corollary~\ref{cor:poly}]
If $u$ is a $p$-harmonic polynomial of degree $d\geq 2$, we again
have \eqref{eq:cleared}. This time, letting $P$ be the highest degree
homogeneous part of $u$, we get $\E_p(P)=0$ by taking the terms of
degree $3d-4$. This contradicts Corollary~\ref{cor:homogeneous}.
\end{proof}

\bibliographystyle{amsalpha}
\bibliography{polynomial_bernstein_and_lewis}

\end{document}